\documentclass[12pt,twoside]{article}
\usepackage{amssymb,amsmath,amsthm,latexsym}
\usepackage{amsfonts}
  \usepackage{amsfonts}
\usepackage{graphicx}
\usepackage[colorlinks,linkcolor=blue]{hyperref}
\usepackage{soul}
\usepackage{color, xcolor}
\usepackage{longtable}

\newtheorem{theorem}{Theorem}[section]

\newtheorem{conjecture}[theorem]{Conjecture}
\newtheorem{corollary}[theorem] {Corollary}

\newtheorem{lemma} [theorem]{Lemma}

\newtheorem{problem}{Problem}
\newtheorem{proposition}[theorem]{Proposition}
\newtheorem*{remark}{Remark}

\vspace{5cm}

\begin{document}
   
\setcounter{page}{1}                                 

\markboth {\hspace*{-9mm} \centerline{\footnotesize \sc
On the gcd of central binomial coefficients}}
{ \centerline {\footnotesize \sc  
C.-L.~Chung} \hspace*{-9mm}              
               }

\begin{center}
{ 
       {\Large \textbf { \sc  On the greatest common divisor of central binomial coefficients with coprime lower and upper indices
                               }
       }
\\

\medskip

{\sc Chan-Liang Chung}\\
{\footnotesize School of Mathematics and Statistics, Fuzhou University, Fuzhou 350108, China}
\\
{\footnotesize E-mail:\it{andrechung@fzu.edu.cn}}
\\

}
\end{center}
\thispagestyle{empty}


\begin{abstract}  
{\footnotesize 
This paper studies the greatest common divisor of the binomial coefficients in the central band determined by the Soul\'{e} threshold, with emphasis on the lower indices that are coprime to the upper index. A new proof of the known formula for the full central band is given by Kummer's theorem. For the coprime family, the prime divisors are determined for every odd upper index and for every sufficiently large upper index. They are the prime of the largest prime power not exceeding the upper index, together with the prime divisors of the upper index. This common divisor is a multiple of the product of the upper index and this prime whenever the upper index is not a prime power. The exact exponent of this distinguished prime is found in a wide range of cases, and the whole problem is reduced to the exponents of finitely many primes. An infinite family built from powers of two shows that the natural formula can fail by an extra power of two. Several conjectures are proposed with numerical evidence, and their links with gaps between prime powers and with the ternary digits of powers of two are discussed.
}
\end{abstract}




\vspace{10px}

\section{Introduction}
\allowdisplaybreaks A classical theorem of Kummer \cite{Kummer} (see also \cite{Granv}) identifies the exponent of a prime $p$ in $\binom{n}{k}$ with the number of carries when $k$ and $n-k$ are added in base $p$, or equivalently, with the number of borrows when $k$ is subtracted from $n$ in base $p$. For a positive integer $n$ and a prime $p$, let $\nu_p(n)$ denote the largest integer $t$ with $p^{t}\mid n$, and write $\nu_p\binom{n}{k}$ for $\nu_{p}\!\left(\binom{n}{k}\right)$. Kummer's theorem then reads
\[
\nu_p\binom{n}{k}=\#\{\text{base }p\text{ borrows required by }n-k\},
\]
and it is the main tool of this paper. Every positive integer $n$ has a unique base $p$ expansion $n=\sum_{i=0}^t a_ip^i=(a_t, a_{t-1}, \dots, a_0)_p$ with $a_t\geq 1$ and $0\leq a_i\leq p-1$.

For a finite set $S$ of positive integers, $\gcd S$ denotes the greatest common divisor of its elements, with $\gcd S=0$ if $S$ is empty. Note that $\nu_p(\gcd S)=\min_{m\in S}\nu_p(m)$. In 1909, Ram \cite{Ram} observed that the greatest common divisor of the interior binomial coefficients $\binom{n}{k}$ ($1\leq k\leq n-1$) equals $p$ if $n$ is a power of a prime $p$, and equals $1$ otherwise. This fact follows at once from Kummer's theorem and has inspired many extensions, see \cite{Alb72, Hong16, JOS85, M17, Mendel71}. For instance, Hong \cite{Hong16} proved
\[
\gcd\left\{\binom{mn}{k}:1\leq k\leq mn,\; \gcd(k,m)=1\right\}=m\prod_{\text{prime }p\mid \gcd(m,n)}p^{\nu_p(n)},
\]
and McTague \cite{M17} showed that for integers $n>q>0$ and a prime $p\equiv 1\pmod q$, the $p$-adic valuation of $\gcd\{\binom{n}{qk}: 1\leq k<n/q\}$ equals $1$ if the base $p$ digit sum of $n$ is at most $q$, and equals $0$ otherwise.

Following Soul\'{e} \cite{Soule}, for an integer $n\geq 2$ let $b(n)$ be the smallest non-negative integer $b$ such that the binomial coefficients $\binom{n}{k}$ with $b<k<n-b$ have a nontrivial common divisor. By a theorem of Granville (see \cite{Soule}), $b(n)=n-p^{e}$, where $p^{e}$ is the largest prime power not exceeding $n$. This prime power is determined by $n$, and so are $p$ and $e$. Throughout the paper,
\[
p=p(n),\qquad e=e(n),\qquad n=p^{e}+b(n),
\]
and the dependence on $n$ is suppressed when no confusion can arise. The range $b(n)<k<n-b(n)$ is called the central band. Moreover, $b(n)\leq n/4$ for all $n\geq 2$, and the theorem of Baker, Harman and Pintz \cite{BHP} gives an absolute constant $N_1$ such that $b(n)\leq n^{21/40}$ for all $n\geq N_1$. The following lemma is basic.
\begin{lemma}[Lemma 2.6, Chiu et al. \cite{CYZ23}]\label{lem1}
For each integer $n\geq 2$ with $n\neq 6$, there exists $k$ satisfying $b(n)<k<n-b(n)$ and $\gcd(n,k)=1$.
\end{lemma}

Let $A_1(n)=\{\binom{n}{k}:1\leq k\leq n-1,\ \gcd(n,k)=1\}$ and $A_{>1}(n)=\{\binom{n}{k}:1\leq k\leq n-1,\ \gcd(n,k)>1\}$. Hong \cite{Hong16} proved $\gcd A_{1}(n)=n$ for every $n\geq 2$ and posed the following two problems.\\
\\
\textbf{Problem A.} Determine $\gcd A_{>1}(n)$ for each integer $n\geq 2$.\\
\\
\textbf{Problem B.} Determine $\gcd B(n)$, $\gcd B_1(n)$ and $\gcd B_{>1}(n)$, where
\[
B(n)=\left\{\binom{n}{k}:b(n)<k<n-b(n)\right\},
\]
and $B_1(n)$ and $B_{>1}(n)$ consist of the elements of $B(n)$ with $\gcd(n,k)=1$ and with $\gcd(n,k)>1$, respectively.

Xiao et al. \cite{Xiao22} proved $\gcd B(n)=p$. Partial results on Problem A and on $\gcd B_{>1}(n)$ appear in \cite{CY26, CYZ25}. For $B_1(n)$, Chiu et al. \cite{CYZ23} proved the following result. Let $n\geq2$ with $n\neq6$, and let $\ell<n$ be a prime with $\ell\nmid n$, and write $n=a\ell^m+r$ with $0<a<\ell$ and $0<r<\ell^m$. Then $\nu_\ell(\gcd B_1(n))$ equals $1$ if $a=1$ and $r=b(n)$, and equals $0$ otherwise, provided that $b(n)\leq\sqrt n$ or $n$ is sufficiently large. In other words, under these conditions a prime $\ell\nmid n$ divides $\gcd B_1(n)$ exactly when $\ell=p$.

This paper treats these questions by base $p$ arguments. Section 2 gives a new proof of $\gcd B(n)=p$. Section 3 shows that the prime divisors of $\gcd B_1(n)$ are exactly $p$ and the prime divisors of $n$ for every odd $n$ and every sufficiently large $n$, and that $np\mid\gcd B_1(n)$ whenever $n$ is not a prime power. Section 4 studies the exact exponents. It shows $\nu_p(\gcd B_1(n))=1$ in a wide range of cases, reduces $\gcd B_1(n)$ to the exponents of the prime divisors of $n$, and treats the family $n=2^r+2$, for which $\gcd B_1(n)\neq np$. Section 5 collects conjectures and open problems.

\section[The gcd of B(n)]{The greatest common divisor of $B(n)$}
This section gives a proof of $\gcd B(n)=p$ that differs from the argument of Xiao et al. \cite{Xiao22}. The constructions below are used again in later sections.

\begin{theorem}\label{thm2}
For every integer $n\geq 2$, $\gcd B(n)=p$.
\end{theorem}
\begin{proof}
Since $b(n)\leq n/4$, $b(n)\leq p^e/3<p^e$. Hence
\[
n=(1,a_{e-1},\ldots,a_0)_p,\qquad b(n)=(a_{e-1},\ldots,a_0)_p ,
\]
where $a_{e-1}=0$ is allowed. Let $b(n)<k<p^e=n-b(n)$. Then $k$ has at most $e$ base $p$ digits. If $n-k$ had no borrow, every digit of $k$ would be at most the corresponding digit of $b(n)$, and $k\leq b(n)$ would follow, a contradiction. Thus $p$ divides every element of $B(n)$.

Next, $a_{e-1}p^{e-1}\leq b(n)\leq p^e/3$ gives $a_{e-1}\leq p/3<p-1$. Put $k=(a_{e-1}+1)p^{e-1}$. Then $b(n)<k<p^e$, and $n-k$ has exactly one borrow, at the position $e-1$. Hence $\nu_p\binom{n}{k}=1$ and $\nu_p(\gcd B(n))=1$.

Finally, let $q\neq p$ be a prime. If $q>n$, then the subtraction $n-k$ has no borrow in base $q$, so Kummer's theorem gives $q\nmid\binom nk$. Let $q\leq n$, let $q^s$ ($s\geq1$) be the largest power of $q$ not exceeding $n$, and write $n=Aq^s+R$ with $0\leq R<q^s$. Then $1\leq A<q$ since $q^{s+1}>n$, and $q^s<p^e$ since $q^s$ is a prime power not exceeding $n$ different from $p^e$. For $0\leq t\leq A-1$, the base $q$ digits of $k=tq^s+R$ do not exceed those of $n$, so $n-k$ has no borrow and $q\nmid\binom nk$. It remains to choose such $t$ with $k$ in the central band.

If $q^s>b(n)$, take $t=A-1$, that is, $k=n-q^s$. Then $b(n)=n-p^e<k<n-b(n)$. If $q^s\leq b(n)$, the central band has length $n-2b(n)\geq n/2\geq 2b(n)\geq 2q^s$, so it contains a number $k=tq^s+R$ with $t\in\mathbb{Z}$. From $k>b(n)\geq q^s>R$ and $k<n=Aq^s+R$, it follows that $1\leq t\leq A-1$. In both cases $q\nmid\gcd B(n)$, and therefore $\gcd B(n)=p$.
\end{proof}

\section{Prime divisors of \texorpdfstring{$\gcd B_1(n)$}{gcd B1(n)}}
By Ram's theorem, $\gcd B_1(p)=p$ for a prime $p$, and by Albree's theorem \cite{Alb72}, $\gcd B_1(p^r)=p^r$ for every prime power $p^r$. Henceforth $n>2$ and $n\neq6$, so that $B_1(n)\neq\emptyset$ by Lemma \ref{lem1}. Since $B_1(n)\subseteq A_1(n)$ and $\gcd A_1(n)=n$,
\[
n\mid\gcd B_1(n).
\]
For a prime $q$ and non-negative integers $x,y$, write $x\preceq_q y$ if every base $q$ digit of $x$ is at most the corresponding digit of $y$.

\begin{lemma}\label{lem-criterion}
Let $q$ be a prime divisor of $n$ and $t=\nu_q(n)$. For every $k$ with $1\leq k\leq n-1$ and $\gcd(n,k)=1$,
\[
\nu_q\binom nk=t+\nu_q\binom{n-1}{k-1}\geq t,
\]
with equality if and only if $k-1\preceq_q n-1$. In particular, $\nu_q(\gcd B_1(n))\geq\nu_q(n)$, with equality if and only if $k-1\preceq_q n-1$ for some $\binom nk\in B_1(n)$.
\end{lemma}
\begin{proof}
The identity follows from $\binom nk=\frac nk\binom{n-1}{k-1}$ and $q\nmid k$. By Kummer's theorem, $\nu_q\binom{n-1}{k-1}=0$ if and only if the subtraction $(n-1)-(k-1)$ has no borrow, that is, $k-1\preceq_q n-1$.
\end{proof}

Since $t=\nu_q(n)$, the lowest $t$ base $q$ digits of $n-1$ all equal $q-1$. This simple fact is used repeatedly below. The next result shows that the primes $q\nmid np$ are excluded for large $n$.

\begin{proposition}\label{prop4}
The prime $p$ divides $\gcd B_1(n)$. Moreover, there is an absolute constant $N\geq N_1$ such that, for every $n\geq N$ and every prime $q\neq p$, $q\mid\gcd B_1(n)$ implies $q\mid n$.
\end{proposition}
\begin{proof}
The first assertion holds because $p$ divides every element of $B(n)$ by the proof of Theorem \ref{thm2}. Let $q\neq p$ be a prime with $q\nmid n$. If $q>n$, then the subtraction $n-k$ has no borrow in base $q$, so Kummer's theorem gives $q\nmid\binom nk$. Let $q\leq n$, and let $q^s$ be the largest power of $q$ not exceeding $n$. If $q^s>b(n)$, the index $k=n-q^s$ from the proof of Theorem \ref{thm2} satisfies $\gcd(n,k)=\gcd(n,q^s)=1$ and $q\nmid\binom nk$.

Assume now $q^s\leq b(n)$ and $n\geq N_1$. Then $q^s\leq n^{21/40}$. If $s\geq2$, then $q^{s+1}>n$ gives $q^s>n^{s/(s+1)}\geq n^{2/3}$, which is impossible. Hence $s=1$, $q\leq b(n)$ and $q^2>n$. Let $g(n)$ be the Jacobsthal function, that is, the least positive integer such that any $g(n)$ consecutive integers contain an integer coprime to $n$. By Kanold's bound \cite{Kanold}, $g(n)\leq 2^{\omega(n)}$, where $\omega(n)$ is the number of distinct prime divisors of $n$. Since $\omega(n)=O(\log n/\log\log n)$, there is an absolute constant $N_2$ with $2^{\omega(n)}<\frac12 n^{19/40}$ for $n\geq N_2$. Put $N=\max\{N_1,N_2\}$, which does not depend on $q$. For $n\geq N$, the open interval $(b(n)/q,\,p^e/q)$ has length
\[
\frac{n-2b(n)}{q}\geq\frac{n/2}{n^{21/40}}=\frac12 n^{19/40}>g(n),
\]
so it contains an integer $c$ with $\gcd(c,n)=1$. Then $b(n)<cq<p^e$. Put $k=cq$. Then $k$ lies in the central band and $\gcd(n,k)=\gcd(n,cq)=1$. Write $n=Aq+R$ with $0\leq R<q$. Since $q^2>n$, $A<q$, and $cq<n<(A+1)q$ gives $c\leq A$. Thus $n=(A,R)_q$ and $k=(c,0)_q$, so $n-k$ has no borrow and $q\nmid\binom{n}{k}$.
\end{proof}

For odd $n$, the assumption $n\geq N$ can be removed.

\begin{lemma}\label{lem-odd}
Let $n$ be odd, and let $q\neq p$ be a prime with $q\nmid n$. Then $q\nmid\gcd B_1(n)$.
\end{lemma}
\begin{proof}
Let $q\leq n$, since for $q>n$ the subtraction $n-k$ has no borrow in base $q$ and Kummer's theorem gives $q\nmid\binom{n}{k}$. Let $q^s$ ($s\geq1$) be the largest power of $q$ not exceeding $n$. As in the proof of Theorem \ref{thm2}, $q^s<p^e$ and $n=Aq^s+R$ with $1\leq A<q$ and $0\leq R<q^s$. Let $a\geq0$ be the least integer with $2^aq^s>b(n)$. If $a=0$, then $2^aq^s=q^s<p^e$. If $a\geq1$, then $2^{a-1}q^s\leq b(n)$, and $2^aq^s\leq 2b(n)<3b(n)\leq p^e$. Hence $k=2^aq^s$ lies in the central band, and $\gcd(n,k)=1$ because $n$ is odd and $q\nmid n$. Moreover, $2^aq^s<n<(A+1)q^s$ gives $2^a\leq A$. Since $n=(A,r_{s-1},\ldots,r_0)_q$ and $k=(2^a,0,\ldots,0)_q$, the subtraction $n-k$ has no borrow, and $q\nmid\binom{n}{k}$.
\end{proof}

For a positive integer $m$, the radical $\operatorname{rad}(m)$ is the product of the distinct prime divisors of $m$, with $\operatorname{rad}(1)=1$.

\begin{theorem}\label{thm6}
Suppose that $n$ is odd or $n\geq N$. Then the prime divisors of $\gcd B_1(n)$ are exactly $p$ and the prime divisors of $n$, that is,
\[
\operatorname{rad}\bigl(\gcd B_1(n)\bigr)=\operatorname{rad}(np).
\]
\end{theorem}
\begin{proof}
The prime $p$ and every prime $q\mid n$ divide $\gcd B_1(n)$, by Proposition \ref{prop4} and Lemma \ref{lem-criterion}. No other prime divides $\gcd B_1(n)$, by Lemma \ref{lem-odd} for odd $n$ and by Proposition \ref{prop4} for $n\geq N$.
\end{proof}

When $p\mid n$, the divisibility $n\mid\gcd B_1(n)$ gives no extra factor $p$. The next proposition supplies it.

\begin{proposition}\label{prop7}
Suppose $b(n)>0$ and $p\mid b(n)$. Then $\nu_p(\gcd B_1(n))\geq\nu_p(n)+1$.
\end{proposition}
\begin{proof}
Let $\beta=\nu_p(n)$. Since $p\mid b(n)$ and $0<b(n)<p^e$, $\beta=\nu_p(b(n))$ and $1\leq\beta<e$. Thus
\[
n=(1,a_{e-1},\ldots,a_\beta,0,\ldots,0)_p,\qquad a_\beta\neq0 .
\]
Let $\binom{n}{k}\in B_1(n)$ and $k=(c_{e-1},\ldots,c_0)_p$. Since $p\nmid k$, $c_0\neq0$, and $n-k$ has a borrow at each of the positions $0,\ldots,\beta-1$. Suppose that no further borrow occurs. Then $c_\beta<a_\beta$ and $c_i\leq a_i$ for $\beta<i\leq e-1$, so
\[
k\leq \sum_{i\geq\beta}c_ip^i+(p^\beta-1)<\sum_{i\geq\beta}a_ip^i=b(n),
\]
a contradiction. Hence $\nu_p\binom{n}{k}\geq\beta+1$.
\end{proof}

\begin{corollary}\label{cor-np}
If $n$ is not a prime power, then $np\mid\gcd B_1(n)$.
\end{corollary}
\begin{proof}
If $p\nmid n$, this follows from $n\mid\gcd B_1(n)$ and Proposition \ref{prop4}. If $p\mid n$, then $b(n)>0$ and $p\mid b(n)$, and Proposition \ref{prop7} gives the extra factor $p$.
\end{proof}


\section{Exact exponents}
By Corollary \ref{cor-np}, $\gcd B_1(n)$ is a multiple of $np$ whenever $n$ is not a prime power. This section studies when the two numbers are equal. Assume from now on that $b(n)>0$. The first step is the exponent of $p$ when $p\nmid n$, or equivalently, $p\nmid b(n)$.

\begin{lemma}\label{lem10}
Suppose $p\nmid b(n)$, and write $n=(1,a_{e-1},\ldots,a_0)_p$. Then $a_{e-1}\leq p/3$. If an integer $c$ satisfies $a_{e-1}<c\leq p-1$ and $\gcd(c,n)=1$, then $k=c p^{e-1}$ satisfies $\binom{n}{k}\in B_1(n)$ and $\nu_p\binom{n}{k}=1$.
\end{lemma}
\begin{proof}
The bound $a_{e-1}\leq p/3$ appears in the proof of Theorem \ref{thm2}. Since $b(n)<(a_{e-1}+1)p^{e-1}\leq k<p^e$, the index $k$ lies in the central band. As $p\nmid n$, $\gcd(n,k)=\gcd(n,c)=1$. Finally $k=(c,0,\ldots,0)_p$, so $n-k$ has exactly one borrow, at the position $e-1$.
\end{proof}

\begin{proposition}\label{prop-nup}
Suppose $p\nmid b(n)$. Then $\nu_p(\gcd B_1(n))=1$ in each of the following cases.
\begin{enumerate}
\item[(i)] $e\leq2$.
\item[(ii)] $n$ is odd.
\item[(iii)] $n\geq N_1$.
\end{enumerate}
\end{proposition}
\begin{proof}
By Proposition \ref{prop4}, it suffices to find $c$ as in Lemma \ref{lem10}.

If $e=1$, then $a_0=b(n)$, and Lemma \ref{lem1} gives $c$ with $b(n)<c<p$ and $\gcd(c,n)=1$.

If $e=2$ and $a_1=0$, take $c=1$. If $e=2$, $a_1>0$ and $p\geq29$, then by Ramanujan's theorem \cite{Ramanujan}, $\pi(x)-\pi(x/2)\geq4$ for $x\geq29$, so the interval $(p/2,p)$ contains at least three primes. Since $n\leq\frac43p^2<\frac{p^3}{8}$, at most two of them divide $n$, and any other one serves as $c$ because $c>p/2>a_1$. For $p\leq23$, let $p'$ be the least prime greater than $p^2$. For $p\in\{2,3,5,7,11,13,17,19,23\}$, the corresponding values of $p'$ are $5,11,29,53,127,173,293,367,541$, respectively, and each is less than $p^2+p$. Since $p^2$ is the largest prime power not exceeding $n$, one has $n<p'$ and hence $b(n)<p$. Thus $a_1=0$, and $c=1$ works.

If $n$ is odd, let $2^j$ be the least power of $2$ exceeding $a_{e-1}$. Then $2^j\leq\max\{1,2a_{e-1}\}\leq 2p/3$. For $p=2$, this gives $a_{e-1}=0$ and $2^j=1=p-1$. For odd $p$, it gives $2^j<p$. Hence $c=2^j$ works, since $n$ is odd.

If $n\geq N_1$ and $e\geq3$, then $n\leq\frac43p^e$, and
\[
b(n)\leq n^{21/40}\leq\left(\tfrac43\right)^{21/40}p^{21e/40}<p^{e-1},
\]
because $p^{19e/40-1}\geq2^{17/40}>(\frac43)^{21/40}$. Thus $a_{e-1}=0$, and $c=1$ works. Together with case (i), this proves case (iii).
\end{proof}

The results so far reduce $\gcd B_1(n)$ to the exponents of the prime divisors of $n$.

\begin{theorem}
Let $n$ be an integer that is not a prime power, and suppose that $n$ is odd or $n\geq N$. For each prime $q\mid n$, put $\delta_q(n)=\nu_q(\gcd B_1(n))-\nu_q(np)$. Then $\delta_q(n)\geq0$ and
\[
\gcd B_1(n)=np\prod_{q\mid n}q^{\delta_q(n)}.
\]
\end{theorem}
\begin{proof}
Let $q$ be a prime. If $q\nmid np$, then $q\nmid\gcd B_1(n)$ by Lemma \ref{lem-odd} or Proposition \ref{prop4}. If $q=p\nmid n$, then $\nu_p(\gcd B_1(n))=1=\nu_p(np)$ by Proposition \ref{prop-nup}. If $q\mid n$, then $\delta_q(n)\geq0$ by Corollary \ref{cor-np}.
\end{proof}

For a prime $q\mid n$ with $q\neq p$, Lemma \ref{lem-criterion} shows that $\delta_q(n)=0$ if and only if some $\binom{n}{k}\in B_1(n)$ satisfies $k-1\preceq_q n-1$. For odd $n$, powers of $2$ provide such indices.

\begin{proposition}\label{prop13}
Let $n$ be odd and not a prime power, with $p\nmid n$, and let $2^{\lambda}$ be the least power of $2$ exceeding $b(n)$. If $q\mid n$ and $q^{\nu_q(n)}>2^{\lambda}$, then $\delta_q(n)=0$. In particular, $\gcd B_1(n)=np$ if $q^{\nu_q(n)}>2b(n)$ for every prime $q\mid n$, and also if $p=2$ and $b(n)\leq3$.
\end{proposition}
\begin{proof}
Let $t=\nu_q(n)$ and $k=2^{\lambda}$. Since $2^{\lambda-1}\leq b(n)$, $b(n)<k\leq2b(n)<p^e$, and $\gcd(n,k)=1$ as $n$ is odd. The lowest $t$ base $q$ digits of $n-1$ equal $q-1$, and $k-1<q^t$, so $k-1\preceq_q n-1$. Lemma \ref{lem-criterion} gives $\delta_q(n)=0$. The first special case follows from $2^{\lambda}\leq2b(n)$. If $p=2$ and $b(n)=1$, then $2^\lambda=2<q$ for every $q\mid n$. If $p=2$ and $b(n)=3$, then $3\nmid n$, so $q^t\geq5>4=2^\lambda$.
\end{proof}

The hypothesis $q^{\nu_q(n)}>2^{\lambda}$ in Proposition \ref{prop13} cannot be dropped, and $\gcd B_1(n)=np$ does fail for some odd $n$. The criterion of Lemma \ref{lem-criterion} shows why: if $n-1$ has few nonzero base $q$ digits, then only a few indices $k$ satisfy $k-1\preceq_q n-1$, and the condition $\gcd(n,k)=1$ can remove all of them. This happens for $n=3^d+6$. See Problem in the next section.

When $p\mid b(n)$, the equality $\gcd B_1(n)=np$ may fail. A direct computation gives the following values.
\[
\begin{array}{c|c|c|c}
n & p^e+b(n) & \gcd B_1(n) & \gcd B_1(n)/(np)\\ \hline
34   & 2^5+2 & 2^3\cdot 17 & 2\\
246  & 3^5+3 & 2\cdot 3^2\cdot 41 & 1\\
630  & 5^4+5 & 2\cdot 3^2\cdot 5^2\cdot 7 & 1\\
2196 & 3^7+9 & 2^2\cdot 3^3\cdot 61 & 1
\end{array}
\]
The value for $n=34$ is explained by the following theorem.

\begin{theorem}\label{thm-2r2}
Let $r\geq3$ and $n=2^r+2$. Then $\nu_2(\gcd B_1(n))=3$, and in particular $\gcd B_1(n)\neq np$. More precisely, the following hold.
\begin{enumerate}
\item[(i)] If $2^r+1$ is not a prime power, then $p=2$, $b(n)=2$. Put $\delta=\nu_3(\gcd B_1(n))-\nu_3(n)$. Then $\delta\geq0$ and $\gcd B_1(n)=2np\cdot3^{\delta}$, with $\delta=0$ whenever $r\not\equiv0\pmod6$.
\item[(ii)] If $2^r+1$ is a prime power, that is, $r=3$ or $2^r+1$ is a Fermat prime, then $b(n)=1$ and $\gcd B_1(n)=4np$, where $p=3$ if $r=3$ and $p=2^r+1$ otherwise.
\end{enumerate}
\end{theorem}
\begin{proof}
Since $n=2(2^{r-1}+1)$ is not a prime power, $p^e=2^r+1$ in case (ii) and $p^e=2^r$ in case (i). If $2^r+1$ is a nontrivial prime power, write $2^r+1=a^m$ with $a>1$ and $m>1$. Mih\u{a}ilescu's theorem \cite{Mih04}, applied to $a^m-2^r=1$, gives $a=3$, $m=2$ and $r=3$. If the exponent is $1$, then $2^r+1$ is prime, and its primality forces $r$ to be a power of $2$. This gives the description in case (ii). In both cases, the indices $k$ in the central band with $\gcd(n,k)=1$ are odd integers with $3\leq k\leq2^r-1$.

\emph{The prime $2$.} For $k=2^{r-2}+1$, the relation $n=4k-2$ gives $\gcd(n,k)=1$, and the binary subtraction $n-k$ has borrows exactly at the positions $0$, $r-2$ and $r-1$. Conversely, let $k$ be such an index. The binary digits of $n$ equal $1$ exactly at the positions $1$ and $r$, and $n-k$ has a borrow at the position $0$. If $k$ has digit $1$ at the position $1$, then borrows occur at all positions $0,\ldots,r-1$. Otherwise let $j\geq2$ be the least position where $k$ has digit $1$. Then borrows occur exactly at the positions $0$ and $j,\ldots,r-1$, which gives $1+r-j$ borrows. This number is at least $3$ unless $j=r-1$, and in that case $k=2^{r-1}+1=n/2$, which is not coprime to $n$. Hence $\nu_2(\gcd B_1(n))=3$.

\emph{Odd primes $q\nmid np$.} If $q>n$, Kummer's theorem gives $q\nmid\binom{n}{k}$ because $n-k$ has no base-$q$ borrow. Hence assume $q\leq n$, and let $q^s$ be the largest power of $q$ not exceeding $n$. Then $q^s\geq3$ is odd, so $q^s\neq n$ and $q^s\neq n-2$. Also $q^s\neq n-1$, since $n-1$ is not a prime power in case (i) and equals $p^e$ in case (ii). Hence $3\leq q^s\leq n-3$, and $k=n-q^s$ lies in the central band with $\gcd(n,k)=1$. As in the proof of Theorem \ref{thm2}, $q\nmid\binom{n}{k}$.

\emph{Odd primes $q\mid n$.} Let $t=\nu_q(n)$. By Lemma \ref{lem-criterion}, it suffices to find an index $k$ as above with $k-1\preceq_q n-1$. If $r$ is odd, then $n\equiv1\pmod3$, so $q\geq5$, and $k=3$ works because $k-1=2<q-1$. If $r$ is even, then $n\equiv1$ or $3\pmod5$, so $k=5$ is coprime to $n$ and works for every $q\geq7$. For $q=3$ and $r\equiv2\pmod6$ or $r\equiv4\pmod6$, the congruence $n-1\equiv5=(1,2)_3$ or $n-1\equiv8=(2,2)_3\pmod9$ holds, while $k-1=4=(1,1)_3$, so $k=5$ works again. If $r\equiv0\pmod6$, then $n\equiv3\pmod9$, so $\nu_3(n)=1$ and $\delta=\nu_3(\gcd B_1(n))-1\geq0$.

\emph{The prime $p$ in case (ii).} Here $p\nmid n$ and $e\leq2$, so $\nu_p(\gcd B_1(n))=1$ by Proposition \ref{prop-nup}.

Since $\nu_2(n)=1$, these facts give $\gcd B_1(n)=2^3\cdot3^{\delta}\cdot\frac n2=2np\cdot3^{\delta}$ in case (i). In case (ii), $r$ is $3$ or a power of $2$, so $r\not\equiv0\pmod6$, and $\gcd B_1(n)=2^3\cdot\frac n2\cdot p=4np$.
\end{proof}

\begin{remark}
For odd $r\geq5$, the number $2^r+1$ is divisible by $3$ and is not a power of $3$ by Mih\u{a}ilescu's theorem. Hence case (i) applies with $\delta=0$, and $\gcd B_1(2^r+2)=2np=2^{r+2}+8$. In particular, $\gcd B_1(n)\neq np$ for infinitely many $n$ with $p\mid b(n)$. For $r\equiv0\pmod6$, case (i) applies as well, but $\delta=0$ is known only numerically (see Conjecture \ref{conj-delta}).
\end{remark}

\section{Concluding remarks}
The main results can be summarized as follows. The equality $\gcd B(n)=p$ admits a short proof using Kummer's theorem. For all odd $n>2$, as well as all $n\geq N$, the radical of $\gcd B_1(n)$ equals $\operatorname{rad}(np)$. If such $n$ is not a prime power, then $\gcd B_1(n)$ equals $np$ times powers of the prime divisors of $n$, and the exponent of $p$ is exactly $1$ when $p\nmid n$. The family $n=2^r+2$ shows that the extra exponents need not vanish. Several questions remain open.

The restriction to odd or large $n$ comes only from the primes $q\neq p$ with $q^s\leq b(n)$, where $q^s$ is the largest power of $q$ not exceeding $n$. This case never occurs for $q\leq3$, because $q^s>n/q\geq n/3>b(n)$.

\begin{conjecture}\label{conj-gap}
For every integer $n\geq2$ and every prime $q\leq n$ with $q\neq p$, the largest power of $q$ not exceeding $n$ is greater than $b(n)$.
\end{conjecture}

Conjecture \ref{conj-gap} implies Theorem \ref{thm6} for all $n>2$ with $n\neq6$, since the proof of Proposition \ref{prop4} then needs only its first case. Every prime power $q^s$ as above exceeds $\sqrt n$, because $q^s>n/q\geq\sqrt n$ if $q\leq\sqrt n$, and $q^s=q>\sqrt n$ otherwise. Hence the bound $b(n)\leq\sqrt n$ suffices. Let $p_k$ be the largest prime not exceeding $n$, and let $p_{k+1}$ be the next prime. Then $b(n)\leq n-p_k<p_{k+1}-p_k$. Oliveira e Silva, Herzog and Pardi \cite{OHP14} showed that $p_{k+1}-p_k\leq1476$ whenever $p_k<4\cdot10^{18}$. Thus $b(n)\leq1475<\sqrt n$ for $10^8<n\leq4\cdot10^{18}$. A direct computation gives $b(n)\leq\sqrt n$ for $2\leq n\leq10^8$. Therefore Conjecture \ref{conj-gap} holds for all $n\leq4\cdot10^{18}$.

Conversely, the least such prime power $q^s$ as above is asymptotic to $\sqrt n$, so Conjecture \ref{conj-gap} implies $\limsup_{n\to\infty}b(n)/\sqrt n\leq1$. This bound on gaps between prime powers is close in strength to the conjectures of Legendre and Oppermann on primes between consecutive squares (see \cite{Guy04}). Cram\'er's conjecture \cite{Cramer36} would give $b(n)=O((\log n)^2)$ and hence Conjecture \ref{conj-gap} for large $n$. The bound $O(\sqrt n\log n)$, which Cram\'er \cite{Cramer36} derived from the Riemann hypothesis, is not sufficient.

Let $n=3^d+6$, where $d\geq2$ and $d\equiv2\pmod4$. Suppose that $3^d+2=p^e$ for some prime $p$ and integer
$e\geq1$, and that $3^d+4$ is not a prime power. Then $n$ is odd and is not a prime power. Moreover, one
can show that $b(n)=4$, $p\nmid n$, and
\[
3np\mid\gcd B_1(n).
\]
Thus $\delta_3(n)\geq1$, and consequently $\gcd B_1(n)\neq np$.

For example, take $d=14$. Then $3^{14}+2=4782971$ is prime, whereas
\[
3^{14}+4=4782973=13\cdot97\cdot3793
\]
is not a prime power. Here $n=4782975=3\cdot5^2\cdot63773$. A direct computation over all $2\,550\,874$ indices $k$ in the central band satisfying $\gcd(n,k)=1$ gives $\nu_3(\gcd B_1(n))=2,\; \nu_5(\gcd B_1(n))=2$, and $\nu_{63773}(\gcd B_1(n))=1$. Consequently, $\gcd B_1(3^{14}+6)=3np$ and $\delta_3(n)=1$.

This construction would yield infinitely many examples if there were infinitely many integers $d\geq2$ with
$d\equiv2\pmod4$ such that $3^d+2$ is prime and $3^d+4$ is not a prime power. However, the infinitude of such exponents is not known.

In the case $p\mid n$, the equality $\gcd B_1(n)=np$ additionally requires $\nu_p(\gcd B_1(n))=\nu_p(n)+1$, whereas Proposition \ref{prop7} provides only the corresponding lower bound.

\begin{problem}
Describe the odd integers $n>2$ that are not prime powers and satisfy $\gcd B_1(n)\neq np$.

In particular, are there infinitely many integers $d\geq2$ with $d\equiv2\pmod4$ such that $3^d+2$ is prime and $3^d+4$ is not a prime power? Every such $d$ gives an odd integer $n=3^d+6$ satisfying $\gcd B_1(n)\neq np$.

For odd $n$ with $p\mid n$, is
\[
\nu_p(\gcd B_1(n))=\nu_p(n)+1?
\]
\end{problem}

For the family in Theorem \ref{thm-2r2}, only the case $r\equiv0\pmod6$ is open.

\begin{conjecture}\label{conj-delta}
For every positive integer $r\equiv0\pmod6$, $\gcd B_1(2^r+2)=2^{r+2}+8$, that is, $\delta=0$ in Theorem \ref{thm-2r2}.
\end{conjecture}

Let $r\equiv0\pmod6$ and $n=2^r+2$. Then $n=9M+3$ with $M=(2^r-1)/9$. By Kummer's theorem, an index $k$ coprime to $n$ satisfies $\nu_3\binom{n}{k}=1$ if and only if $k=c+9m$ with $c\in\{1,2\}$ and $m\preceq_3M$. Thus Conjecture \ref{conj-delta} asks for such an odd $k$ with $2<k<2^r$ and $\gcd(k,2^{r-1}+1)=1$. A computer search finds an index $k<3^{12}$ with these properties for every $r\equiv0\pmod6$ with $r\leq6000$. The obstacle lies in the base $3$ digits of $2^r$, which are notoriously hard to control. For comparison, Erd\H{o}s \cite{Erdos79} conjectured that the base $3$ expansion of $2^m$ contains the digit $2$ for every $m>8$, and this problem is still open (see \cite{Lag09}).

For even $n$ the picture is different. Among the even $n\leq20000$ that are not prime powers, exactly $43$ satisfy $\gcd B_1(n)\neq np$. Twelve of them are the numbers $2^r+2$ with $3\leq r\leq14$, and the others, such as $12$, $30$, $42$ and $306$, appear to be sporadic. For each of these integers $n$, one has $\delta_q(n)\leq2$ for every prime $q$. Most exceptions come from the prime $q=2$ with $p$ odd, and from values of $n-2$ with few binary digits equal to $1$. Indeed, an index $k$ coprime to $n$ is odd, so $\delta_2(n)=0$ requires $k-1\preceq_2n-2$, and only $2^{u}$ such $k$ exist when $n-2$ has $u$ binary digits equal to $1$. For $n=42$, the candidates are $k=1,9,33,41$, and none of them is admissible.

\begin{problem}
Determine the even integers $n$ that are not prime powers and satisfy $\gcd B_1(n)\neq np$.

Are there infinitely many such $n$ not of the form $2^r+2$?

Is $\delta_q(n)\leq2$ for all such $n$ and all primes $q$?
\end{problem}

It is worth comparing these results with \cite{CY26}. There, the even case of $\gcd A_{>1}(n)$ is the easier one, because $\binom n2$ always belongs to $A_{>1}(n)$. For $\gcd B_1(n)$ the roles are reversed. Odd $n$ admit the powers of $2$ as indices coprime to $n$, and this makes the odd case more accessible.

\medskip
\noindent\textbf{Declaration on the use of AI tools.}
ChatGPT (OpenAI) was used for language editing, LaTeX formatting, and bibliographic checking. AI-assisted wording was incorporated into parts of the exposition of the proofs in Sections 2--4 and the discussion of the conjectures in Section 5. The example $n=3^{14}+6$ in Section 5 was found with the assistance of Claude (Anthropic), and its verification was repeated by direct computation. All mathematical statements and references were checked by the author, who takes responsibility for the final manuscript.

\end{document}